\documentclass[12pt]{amsart}
\usepackage{amscd,amsmath,amsthm,amssymb}
\usepackage{amsfonts,amssymb,amscd,amsmath,enumerate,verbatim}
\usepackage[left]{lineno}
\usepackage{pstricks, pst-plot,pst-3d}
\usepackage{tikz}
\newpsstyle{fatline}{linewidth=1.5pt}
\definecolor{verylight}{gray}{0.97}
\definecolor{light}{gray}{0.9}
\definecolor{medium}{gray}{0.85}
\definecolor{dark}{gray}{0.6}
\def\Nc{{\mathcal N}}

\def\opn#1#2{\def#1{\operatorname{#2}}} 
\opn\chara{char} \opn\length{\ell} \opn\pd{pd} \opn\rk{rk}
\opn\projdim{proj\,dim} \opn\injdim{inj\,dim} \opn\rank{rank}
\opn\depth{depth} \opn\grade{grade} \opn\height{height}
\opn\embdim{emb\,dim} \opn\codim{codim}
\opn\Cl{Cl}

\opn\Tr{Tr} \opn\bigrank{big\,rank}
\opn\superheight{superheight}\opn\lcm{lcm}
\opn\trdeg{tr\,deg}
	\opn\reg{reg} \opn\lreg{lreg} \opn\ini{in} \opn\lpd{lpd}
	\opn\size{size} \opn\sdepth{sdepth}
	\opn\link{link}\opn\fdepth{fdepth}\opn\lex{lex}
	\opn\tr{tr}\opn\del{del}
	\opn\type{type}
	\opn\gap{gap}
	\opn\arithdeg{arith-deg}
	\opn\revlex{revlex}
	\opn\div{div} \opn\Div{Div} \opn\cl{cl} \opn\Cl{Cl}
	\opn\Spec{Spec} \opn\Supp{Supp} \opn\supp{supp} \opn\Sing{Sing}
	\opn\Ass{Ass} \opn\Min{Min}\opn\Mon{Mon}
	\opn\Ann{Ann} \opn\Rad{Rad} \opn\Soc{Soc}
	\opn\Im{Im} \opn\Ker{Ker} \opn\Coker{Coker} \opn\Am{Am}
	\opn\Hom{Hom} \opn\Tor{Tor} \opn\Ext{Ext} \opn\End{End}
	\opn\Aut{Aut} \opn\id{id}
	
	\opn\nat{nat}
	\opn\pff{pf}
	\opn\Pf{Pf} \opn\GL{GL} \opn\SL{SL} \opn\mod{mod} \opn\ord{ord}
	\opn\Gin{Gin} \opn\Hilb{Hilb}\opn\sort{sort}
	\opn\PF{PF}\opn\Ap{Ap}
	\opn\mult{mult}
	\opn\bight{bight}
	\opn\div{div}
	\opn\Div{Div}
	\opn\aff{aff}
	\opn\relint{relint} \opn\st{st}
	\opn\lk{lk} \opn\cn{cn} \opn\core{core} \opn\vol{vol}  \opn\inp{inp} \opn\nilpot{nilpot}
	\opn\link{link} \opn\star{star}\opn\lex{lex}\opn\set{set}
	\opn\width{wd}
	\opn\Fr{F}
	\opn\QF{QF}
	\opn\G{G}
	\opn\type{type}\opn\res{res}
	\opn\conv{conv}
	\opn\Deg{Deg}
	\opn\Sym{Sym}
	\opn\Con{Con}
	\opn\gr{gr}
	
	\def\pot#1#2{#1[\kern-0.28ex[#2]\kern-0.28ex]}

	\opn\dirlim{\underrightarrow{\lim}}
	\opn\inivlim{\underleftarrow{\lim}}
	\def\Implies{\ifmmode\Longrightarrow \else
		\unskip${}\Longrightarrow{}$\ignorespaces\fi}
	\def\implies{\ifmmode\Rightarrow \else
		\unskip${}\Rightarrow{}$\ignorespaces\fi}
	\def\iff{\ifmmode\Longleftrightarrow \else
		\unskip${}\Longleftrightarrow{}$\ignorespaces\fi}

	\let\:=\colon
	\newtheorem{Theorem}{Theorem}[section]

	\newtheorem{Conjecture}[Theorem]{Conjecture}

	\let\epsilon\varepsilon
	\let\kappa=\varkappa
	\def\qed{\ifhmode\textqed\fi
		\ifmmode\ifinner\quad\qedsymbol\else\dispqed\fi\fi}
	\def\textqed{\unskip\nobreak\penalty50
		\hskip2em\hbox{}\nobreak\hfil\qedsymbol
		\parfillskip=0pt \finalhyphendemerits=0}
	\def\dispqed{\rlap{\qquad\qedsymbol}}
	
	\opn\dis{dis}
	\def\pnt{{\raise0.5mm\hbox{\large\bf.}}}
	
	\opn\Lex{Lex}

\begin{document}
\title[Linear quotients ordering]{Linear quotients ordering of the third power of the edge ideal of the pentagon}

\author[T.~Hibi]{Takayuki Hibi}
\author[S.~A.~ Seyed Fakhari]{Seyed Amin Seyed Fakhari}

\address{(Takayuki Hibi) Department of Pure and Applied Mathematics, Graduate School of Information Science and Technology, The University of Osaka, Suita, Osaka 565--0871, Japan}
\email{hibi@math.sci.osaka-u.ac.jp}
\address{(Seyed Amin Seyed Fakhari) Departamento de Matem\'aticas, Universidad de los Andes, Bogot\'a, Colombia}
\email{s.seyedfakhari@uniandes.edu.co}



\begin{abstract}
Let $C_5$ be the pentagon and $I(C_5)$ its edge ideal.  We present a linear quotients ordering of $I(C_5)^3$ for which $I(G)^{4}$ cannot have linear quotients with the {\em efficient} ordering arising naturally from the linear quotients ordering of $I(C_5)^3$.
\end{abstract}	
\maketitle
\thispagestyle{empty}

\section*{Introduction}
Every graph to be studied is finite with no loop, no multiple edge and no isolated vertices.  Let $G$ be a graph on the vertex set $V(G)=\{x_1, \ldots, x_n\}$ and $E(G)$ its edge set.  Let $S=K[x_1, \ldots, x_n]$ denote the polynomial ring in $n$ variables over a field $K$.  If $e=\{x_i,x_j\} \in E(G)$, then $u_e$ stands for the monomial $x_ix_i$.  The {\em edge ideal} of $G$ is the ideal $I_G$ of $S$ generated by those $u_e$ with  $e\in E(G)$.

Fr\"oberg's theorem \cite[Theorem 9.2.3]{HHgtm260} says that $I(G)$ has a linear resolution if and only if the complementary graph \cite[p.~153]{HHgtm260} of $G$ is chordal \cite[p.~155]{HHgtm260}.
The study on powers of edge ideals began with \cite{HHZ}, where it is shown that if the complementary graph of $G$ is chordal, then any power of $G$ has a linear resolution.  Furthermore, it is shown \cite[Theorem 10.1.9]{HHgtm260} that if the complementary graph of $G$ is chordal, then all powers of $G$ has linear quotients.  Ever since, numerous papers on powers of edge ideals have been published.

In 2026, Dupont Garc\'{\i}a \cite{LADG} announced the formula
\[
\reg I(G)^q = \max\{2q, \reg I(G)+q-1\}
\]
for every gapfree graph.  In particular, if $G$ is gapfree, then $I(G)^q$ has a linear resolution if and only if $q \geq \reg I(G) - 1$.  On the other hand, it is unclear if $I(G)^q$ have linear quotients for all $q \geq \reg I(G)-1$.

Let $G$ be a graph with $E(G) = \{e_1, \ldots, e_s\}$ and suppose that a power $I(G)^q$ of $I(G)$ has linear quotients with an ordering
\begin{eqnarray*}
\Nc : u_1  > \cdots > u_r
\end{eqnarray*}
of the generators of $I(G)^q$, where pure powers appear in the ordering with
\[
(u_{e_1})^q > \cdots >(u_{e_s})^q.
\]
Then the ordering
\begin{eqnarray*}
\Nc^{(\sharp)} : u_1 u_{e_1} > \cdots > u_r u_{e_1} > u_1 u_{e_2} > \cdots > u_r u_{e_2} > \cdots > u_r u_{e_s}
\end{eqnarray*}
of the generators of $I(G)^{q+1}$, where $u_i e_j$ is omitted if $u_i e_j = u_k e_\ell$ with $\ell < j$, is called the \emph{efficient ordering} \cite[p.~13]{Pasadena_1} constructed from the ordering $\Nc$.  The conjecture proposed in \cite[Conjecture 4.1]{Pasadena_1} is the following

\begin{Conjecture}
    \label{NewOrleans}
    Let $G$ be a graph and suppose that $I(G)^q$ with $q \geq 1$ has linear quotients with an ordering $\Nc$ of its generators. Then $I(G)^{q+1}$ has linear quotients with the efficient ordering $\Nc^{(\sharp)}$ of its generators.
\end{Conjecture}

In \cite{Pasadena_1} and \cite{Pasadena_2}, to demonstrate that Conjecture \ref{NewOrleans} is believable, several examples of graphs $G$ with non-chordal complementary graphs for which all powers $I(G)^q$ with $q \geq 2$ have linear quotients are introduced.  However, in \cite[Example 3.5]{BDMS}, a counterexample to Conjecture \ref{NewOrleans} for $q=1$ is constructed.  (The complementary graph of the graph $G$ in \cite[Example 3.5]{BDMS} is chordal and all powers $I(G)^q$ have linear quotients.)  As is stated in \cite[Remark 3.6]{BDMS}, Conjecture \ref{NewOrleans} remains open for $q>1$.  In the present paper, we show that the pentagon is a counterexample to Conjecture \ref{NewOrleans} for $q=3$.

\section{Counterexample}
Let $C_5$ be the pentagon on the vertices $\{a, b, c, d, e\}$ with edges $$e_1=\{a,b\}, \, e_2=\{b,c\}, \, e_3=\{c,d\}, \, e_4=\{d,e\}, \, e_5=\{a,e\}.$$
One can easily see that $I(C_5)^3$ has linear quotients with the order
\begin{eqnarray*}
&b^2c^3d, ab^2c^2d, abc^2de, a^2b^2cd, ab^2cde, abc^2d^2,
a^2bcde, a^2b^3c, b^2c^2de, a^2cde^2, &\\
& a^2bde^2, a^2b^2ce,
bc^3d^2, a^2b^2de, abcde^2, a^2bce^2, ab^3c^2, bc^2d^2e,
a^2de^3, abd^2e^2,&\\
& ad^2e^3, abcd^2e, acd^2e^2, bcd^2e^2,
a^3be^2, cd^3e^2, a^3b^2e, ab^2c^2e, a^3e^3, b^3c^3,&\\
&c^2d^3e, ac^2d^2e, a^3b^3, c^3d^3, d^3e^3&
\end{eqnarray*}
of the $35$ generators, where pure powers appear in the ordering
\[
u_{e_5}^3 > u_{e_2}^3 > u_{e_1}^3 > u_{e_3}^3> u_{e_4}^3.
\]
In the efficient ordering of $I(C_5)^4$, the first $35$ generators are divisible by $u_{e_1}=ae$ and the $36$th generator is $b^3c^4d$.  It then follows that each generator of the colon ideal
\begin{eqnarray}
\label{colon}
(ab^2c^3de, \cdots, ad^3e^4):b^3c^4d
\end{eqnarray}
corresponding to the $36$th generator of $I(C_5)^4$ is a multiple of $u_{e_5}=ae$.  Hence the colon ideal (\ref{colon}) cannot be generated by a subset of variables.


\section*{Statements and Declarations}
The authors have no Conflict of interest to declare that are relevant to the content of this article.

\section*{Data availability}
Data sharing does not apply to this article as no new data were created or analyzed in this study.

\end{document}